\documentclass[preprint,12pt,times]{elsarticle}

\usepackage{amssymb,amsmath,amsthm}
\usepackage{color}
\usepackage{geometry}
\usepackage{setspace}
\usepackage{enumitem}
\usepackage[colorlinks, linkcolor=blue, anchorcolor=blue, citecolor=blue]{hyperref}

\usepackage{xurl}
\usepackage{hyperref}
\hypersetup{
  pdftitle={Rigidity of Finite Sums of Weighted Composition Operators on Multivariable Fock Spaces},
  pdfsubject={Boundedness, compactness, and all Schatten classes}
}

\newtheorem{theorem}{Theorem}[section]
\newtheorem{corollary}[theorem]{Corollary}
\newtheorem{lemma}[theorem]{Lemma}
\newtheorem{proposition}[theorem]{Proposition}
\theoremstyle{remark}

\newtheorem{example}[theorem]{Example}
\numberwithin{equation}{section}
\setlist[enumerate,1]{label=\textup{(\roman*)},leftmargin=2.3em,topsep=4pt,itemsep=4pt}

\newcommand{\Fock}{\mathcal{F}}
\newcommand{\C}{\mathbb{C}}
\newcommand{\R}{\mathbb{R}}
\newcommand{\Z}{\mathbb{Z}}
\newcommand{\norm}[1]{\lVert #1\rVert}

\begin{document}

\begin{frontmatter}

\title{%
  Finite Sums of Weighted Composition Operators
on Fock Spaces over $\mathbb{C}^n$
}

\author[label1]{Rong Yang}
\ead{YRong@mail.dlut.edu.cn}

\author[label2]{Zicong Yang\corref{cor1}}
\ead{zc25@hebut.edu.cn; zicongyang@126.com}

\cortext[cor1]{Corresponding author.}

\affiliation[label1]{School of Mathematical Sciences,
Dalian University of Technology, Dalian, Liaoning 116024, China}

\affiliation[label2]{Department of Mathematics,
Hebei University of Technology, Tianjin 300401, China}

\begin{abstract}
We investigate the boundedness, compactness and Schatten class membership
of finite sums of weighted composition operators on Fock spaces over
$\mathbb{C}^n$. For $0<p,q<\infty$, we prove that a finite sum with nonzero
weights and pairwise distinct composition symbols is bounded (respectively,
compact) from $\mathcal{F}^p(\mathbb{C}^n)$ to $\mathcal{F}^q(\mathbb{C}^n)$
if and only if each summand has the corresponding property. In the case $q<p$, boundedness and compactness
are equivalent. We further establish the analogous equivalence for
membership in the Schatten class $S_r$ on $\mathcal{F}^2(\mathbb{C}^n)$
for every $0<r<\infty$.
\end{abstract}


\end{frontmatter}

\section{Introduction and main results}

Let $\mathbb{C}^n$ denote the $n$-dimensional complex Euclidean space and $H(\mathbb{C}^n)$ be the space of all entire functions on $\mathbb{C}^n$. For $0<p<\infty$, the standard Fock space $\Fock^p(\C^n)$ consists of all $f\in H(\mathbb{C}^n)$ such that
\[
  \norm{f}_p^p
    = \left(\frac{p}{2\pi}\right)^n
      \int_{\C^n} |f(z)|^p e^{-p|z|^2/2}\,dV(z) < \infty,
\]
where $dV$ denotes the $2n$-dimensional Lebesgue measure on $\mathbb{C}^n$.

For $u\in H(\C^n)$ and
$\varphi:\C^n\to\C^n$ be an entire map, the weighted composition operator $W_{u,\varphi}$ is defined by 
\[
  W_{u,\varphi}f = u\,(f\circ\varphi),\quad f\in H(\mathbb{C}^n).
\]
When $u=1$, it reduces to the composition operator $C_{\varphi}$.

We consider the following finite sum of weighted composition operators:
\begin{equation}\label{eq:finite-sum}
T=\sum_{j=1}^N W_{u_j,\varphi_j}.
\end{equation}
The finite sum in \eqref{eq:finite-sum} is said to be
\emph{canonical} if $u_j\not\equiv 0$ for every $j=1,\ldots,N$
and the composition symbols $\varphi_1,\ldots,\varphi_N$
are pairwise distinct. Such a representation is obtained by combining the terms with identical
composition symbols and discarding those with identically zero weights. Note that the distinctness of the composition symbols does
not preclude pointwise coincidences. Throughout this paper, we study operators $T$ with a canonical representation.

Our main results are the following.

\begin{theorem}\label{thm:main-boundedness}
Let $n,N\ge1$, and $0<p,q<\infty$. Suppose that $u_1,\ldots,u_N\in H(\mathbb{C}^n)$ are nonzero and
that $\varphi_1,\ldots,\varphi_N$ are pairwise distinct entire maps
from $\mathbb{C}^n$ into itself. Let $T$ be given by \eqref{eq:finite-sum}, then the following statements hold:
\begin{enumerate}
\item $T:\Fock^p(\C^n)\to\Fock^q(\C^n)$ is bounded if and only
  if every $W_{u_j,\varphi_j}:\Fock^p(\C^n)\to\Fock^q(\C^n)$ is bounded.
\item $T:\Fock^p(\C^n)\to\Fock^q(\C^n)$ is compact if and only if every $W_{u_j,\varphi_j}:\Fock^p(\C^n)\to\Fock^q(\C^n)$
  is compact.
\item If $q<p$, then $T$ is bounded if and only if it is compact.
\end{enumerate}
Moreover, 
\begin{equation}\label{eq:operator-norm-comparison}
  \norm{T}_{\Fock^p\to\Fock^q}
    \asymp \sum_{j=1}^N \norm{W_{u_j,\varphi_j}}_{\Fock^p\to\Fock^q},
\end{equation}
with constants independent of the weights.
\end{theorem}

For $0<r<\infty$, let $S_r$ denote the Schatten class consisting of
all compact operators $T$ on $\mathcal{F}^2(\mathbb{C}^n)$ such that
\[
\sum_{k=1}^{\infty}s_k(T)^r<\infty,
\]
where $s_k(T)$ denotes the $k$th singular value of $T$.
Recall that the singular values of $T$ are the eigenvalues of
$(T^*T)^{1/2}$, arranged in nonincreasing order and counted with
multiplicity. For $T\in S_r$, we set
\[
\|T\|_{S_r}
=\left(\sum_{k=1}^{\infty}s_k(T)^r\right)^{1/r}.
\]
This defines a norm for $1\le r<\infty$ and a quasi-norm for $0<r<1$.

\begin{theorem}\label{thm:main-schatten}
Let $n,N\ge1$. Suppose that $u_1,\ldots,u_N\in H(\mathbb{C}^n)$ are nonzero and
that $\varphi_1,\ldots,\varphi_N$ are pairwise distinct entire maps
from $\mathbb{C}^n$ into itself. Let $T$ be given by \eqref{eq:finite-sum} and $0<r<\infty$. Then the operator $T\in S_r(\Fock^2(\C^n))$ if and only if every $W_{u_j,\varphi_j}\in S_r(\Fock^2(\C^n))$. Moreover,
\begin{equation}\label{eq:schatten-norm-comparison}
  \norm{T}_{S_r}^{r}\asymp \sum_{j=1}^N \norm{W_{u_j,\varphi_j}}_{S_r}^{r},
\end{equation}
where the constants depend only on $n,N,r$ and those symbols.
\end{theorem}

The study of composition operators on Fock spaces was initiated by
Carswell, MacCluer and Schuster~\cite{CarswellMacCluerSchuster},
they characterized the boundedness and compactness of composition
operators on $\Fock^2(\C^n)$ and computed their operator norms.
Ueki~\cite{Ueki} and Le~\cite{Le} established necessary and
sufficient conditions for the boundedness and compactness of
weighted composition operators on the Fock space over $\C$.
Mengestie~\cite{Mengestie} investigated Schatten class weighted
composition operators on weighted Fock spaces, including
Fock--Sobolev spaces. Subsequently, Tien and
Khoi~\cite{TienKhoiDifferent,TienKhoiSeveral} gave
boundedness and compactness criteria and obtained essential norm
estimates for weighted composition operators between different
Fock spaces in one and several complex variables.
Related results on large Fock spaces in several complex variables
were proved by Arroussi and Tong~\cite{ArroussiTong}.

The investigation of differences and linear combinations of
composition operators on Fock spaces reveals a rigidity phenomenon that
distinguishes these spaces from many other classical spaces of
holomorphic functions. Choe, Izuchi and Koo~\cite{ChoeIzuchiKoo} showed that a linear
combination of two composition operators on $\Fock^2(\C^n)$
with distinct symbols and nonzero coefficients is bounded,
compact, or belongs to the Schatten class $S_r$ if and only
if both summands have the corresponding property. Cho, Choe and Koo~\cite{ChoChoeKoo}
investigated the analogous problem for finite linear combinations
of composition operators on Fock--Sobolev spaces.
Lieu, Thu and Tien~\cite{LieuThuTien} extended the boundedness
and compactness results for linear combinations of two composition
operators to different Fock spaces in several variables.
For weighted composition operators, Tien and
Khoi~\cite{TienKhoiDifferences,TienKhoiDifferent} studied
boundedness, compactness and essential norms of their differences
in one complex variable. Yang~\cite{Yang} subsequently resolved
the open problem raised in~\cite{TienKhoiDifferences} concerning
the boundedness of such differences from $\Fock^p(\C)$ to
$\Fock^q(\C)$ when $0<q<p<\infty$.

More recently, the rigidity phenomenon for finite sums of weighted
composition operators in one complex variable has been investigated
in~\cite{ChoChoeKooTien,LinLuYangZu,TongYang}.
Cho, Choe, Koo and Tien~\cite{ChoChoeKooTien} characterized
the boundedness and compactness of canonical finite sums of
weighted composition operators between Fock spaces
$\Fock^p(\C)$ and $\Fock^q(\C)$ for all $0<p,q\le\infty$.
Lin, Lu, Yang and Zu~\cite{LinLuYangZu} obtained boundedness,
compactness and Schatten class characterizations for finite sums
of weighted composition operators on the Hilbert Fock space,
as well as two-sided estimates for the essential norm
and the Schatten class norms. Independently, Tong and Yang~\cite{TongYang} established
necessary and sufficient conditions for the boundedness and
compactness of finite sums of weighted composition operators
from $\Fock^p(\C)$ to $\Fock^q(\C)$, for all $0<p,q<\infty$.

The extension of these results to several complex variables
involves additional geometric and analytic difficulties.
As noted in~\cite{ChoChoeKooTien}, the proof
in~\cite{ChoChoeKoo} is incomplete for general entire
symbols but remains valid when the composition symbols
are polynomial maps. In the present paper, the affine form of each composition
symbol is derived directly from the boundedness of the
canonical sum.
Moreover, unlike in one complex variable, two distinct affine
symbols may coincide on an unbounded affine subspace, even when
their linear parts are invertible. A further difficulty arises
from affine symbols with singular linear parts. In this case, the boundedness of
\[
m_j(z)=|u_j(z)|e^{(|\varphi_j(z)|^2-|z|^2)/2}
\]
does not, in general, ensure uniform bounds for the local masses
of the associated pullback measure, since the latter involves
integration along the fibres of $\varphi_j$. These geometric and analytic difficulties motivate a different
approach to the case of several complex variables. The examples in Section~5 provide further illustrations
of these distinctions.

Noting that the normalization of the Gaussian is inessential. If the common Fock
parameter is $\alpha>0$, the isometry $U_\alpha f(z)=f(z/\sqrt{\alpha})$
changes the symbols to $\sqrt{\alpha}\,\varphi_j(z/\sqrt{\alpha})$ and the
weights to $u_j(z/\sqrt{\alpha})$. All statements therefore hold for every
common Gaussian parameter.

Throughout the paper, for two nonnegative quantities $A$ and $B$, we write $A\lesssim B$ (or equivalently $B\gtrsim A$) if there exists an absolute constant $C>0$ such that $A\leq CB$. $A\asymp B$ means that both $A\lesssim B$ and $B\lesssim A$.

The paper is organized as follows. In Section 2, we collect some basic
facts about Fock spaces and establish several auxiliary results.
In Section 3, we present the proof of Theorem~\ref{thm:main-boundedness}.
In particular, we show that the boundedness of the finite sum of
weighted composition operators forces each composition symbol to be
affine with contractive linear part. In Section 4, we obtain a Schatten class criterion for finite sums
of evaluation operators and use it to prove
Theorem~\ref{thm:main-schatten}. Finally, in Section 5, we describe
the associated pullback measures in terms of fibre integrals and
present several examples illustrating the differences between the
one variable and several variable settings.

\section{Preliminaries}

For simplicity, we write $\Fock^p$ for $\Fock^p(\C^n)$ whenever
$0<p<\infty$.
Let
\[
\langle z,w\rangle=\sum_{k=1}^n z_k\overline{w_k}
\]
denote the standard Hermitian inner product on $\C^n$. For each $a\in\C^n$,
the reproducing kernel and the normalized reproducing kernel
of $\Fock^2$ at $a$ are given, respectively, by
\[
K_a(z)=e^{\langle z,a\rangle},\qquad
k_a(z)=e^{\langle z,a\rangle-|a|^2/2}.
\]
For $z\in\C^n$ and $r>0$, put
\[
B(z,r)=\{w\in\C^n:|w-z|<r\}
\]
denote the Euclidean ball centered at $z$ with radius $r$.

\begin{lemma}\label{lem:gaussian}
Let $0<p<\infty$. Then the following assertions hold:
\begin{enumerate}
\item For each $a\in\C^n$, the operator
  $V_a:\Fock^p\to\Fock^p$ defined by
  \[
    (V_a f)(z)=k_a(z)f(z-a)
  \]
  is an isometry. In particular, $\norm{k_a}_p=1$.

\item For every $f\in\Fock^p$ and $z\in\C^n$, 
  \[
    |f(z)|e^{-|z|^2/2}\le \norm{f}_p.
  \]
  Moreover, for each $r>0$, there exists a constant $C_{p,n,r}>0$
  such that
  \begin{equation}\label{eq:local-submean}
    |f(z)|^p e^{-p|z|^2/2}
    \le C_{p,n,r}\int_{B(z,r)}
    |f(w)|^p e^{-p|w|^2/2}\,dV(w)
  \end{equation}
  for all $f\in H(\C^n)$ and $z\in\C^n$.

\item Identifying $\C^n$ with $\R^{2n}$, there exists a constant
  $C_{p,n}>0$ such that
  \begin{equation}\label{eq:lattice-synthesis}
    \left\lVert
    \sum_{k\in\Z^{2n}}\lambda_k k_{k+a}
    \right\rVert_p
    \le C_{p,n}
    \left(\sum_{k\in\Z^{2n}}|\lambda_k|^p\right)^{1/p}
  \end{equation}
  for every $a\in\C^n$ and every finitely supported sequence
  $(\lambda_k)_{k\in\Z^{2n}}$ of complex numbers.
\end{enumerate}
\end{lemma}

\begin{proof}
(i) By the definition of $k_a$, we have
\[
|(V_a f)(z)|e^{-|z|^2/2}
=|f(z-a)|e^{-|z-a|^2/2},
\]
which yields
$\norm{V_a f}_p=\norm{f}_p$. Hence, $V_a$ is an isometry of
$\Fock^p$. It follows from $V_a1=k_a$ that
$\norm{k_a}_p=1$.

(ii) Applying the submean inequality to $|f|^p$ and then integrating
against the radial part of the normalized Gaussian measure,
we obtain
\[
|f(0)|^p\le\norm{f}_p^p.
\]
Replacing $f$ by $V_{-z}f$ in the above inequality and invoking (i), we have
\[
|f(z)|e^{-|z|^2/2}
=|(V_{-z}f)(0)|
\le\norm{V_{-z}f}_p=\norm{f}_p.
\]

For any $f\in H(\C^n)$, using the submean inequality to
$|V_{-z}f|^p$ on $B(0,r)$, we obtain
\[
\begin{aligned}
|f(z)|^p e^{-p|z|^2/2}
&\le \frac{1}{V(B(0,r))}
\int_{B(0,r)}|(V_{-z}f)(w)|^p\,dV(w)\\
&\leq C_{p,n,r}\int_{B(z,r)}
|f(w)|^p e^{-p|w|^2/2}\,dV(w).
\end{aligned}
\]
This proves \eqref{eq:local-submean}.

(iii) By the definition of the normalized reproducing kernels,
\[
\left|\sum_{k\in\Z^{2n}}\lambda_k k_{k+a}(z)\right|
e^{-|z|^2/2}
\le
\sum_{k\in\Z^{2n}}|\lambda_k|e^{-|z-k-a|^2/2}.
\]
If $0<p\le1$, combining the subadditivity of $t\mapsto t^p$ with (i), we have
\[
\left\lVert
\sum_{k\in\Z^{2n}}\lambda_k k_{k+a}
\right\rVert_p^p
\le \sum_{k\in\Z^{2n}}|\lambda_k|^p\norm{k_{k+a}}_p^p
=\sum_{k\in\Z^{2n}}|\lambda_k|^p.
\]

If $1<p<\infty$, H\"older's inequality yields
\[
\left(
\sum_{k\in\Z^{2n}}|\lambda_k|e^{-|z-k-a|^2/2}
\right)^p\le
\left(
\sum_{k\in\Z^{2n}}e^{-|z-k-a|^2/2}
\right)^{p-1}
\sum_{k\in\Z^{2n}}|\lambda_k|^p e^{-|z-k-a|^2/2}.
\]
Writing $z-a=m+t$ with $m\in\Z^{2n}$ and
$t\in[-1/2,1/2)^{2n}$, we have $|t|^2\le n/2$ and
$|t-k|^2\ge\frac12|k|^2-|t|^2.$ It follows that
\[
\sum_{k\in\Z^{2n}}e^{-|z-k-a|^2/2}
=\sum_{k\in\Z^{2n}}e^{-|t-k|^2/2}
\le e^{n/4}\sum_{k\in\Z^{2n}}e^{-|k|^2/4}
<\infty.
\]
Thus the preceding lattice sum is uniformly bounded in $z$ and $a$.
By these estimates and integrating over $\C^n$, we obtain
\[
\left\lVert
\sum_{k\in\Z^{2n}}\lambda_k k_{k+a}
\right\rVert_p^p
\le C_{p,n}\sum_{k\in\Z^{2n}}|\lambda_k|^p.
\]
Taking the $p$th root completes the proof.
\end{proof}

For $k\in\Z^{2n}$, let $Q_k=k+[-1/2,1/2)^{2n}$. These half-open cubes
form a measurable partition of $\C^n$.

\begin{lemma}\label{lem:embedding}
Let $0<p,q<\infty$ and $\mu$ be a positive Borel measure on
$\C^n$. Then the following assertions hold:
\begin{enumerate}
\item If $p\le q$ and $\sup_k\mu(Q_k)<\infty$,
then the natural embedding of $\Fock^p$ into
$L^q(\C^n,e^{-q|w|^2/2}\,d\mu(w))$ is bounded and
\[
\int_{\C^n}|f(w)|^q e^{-q|w|^2/2}\,d\mu(w)
\lesssim
\sup_{k\in\Z^{2n}}\mu(Q_k)\norm{f}_p^q,\quad \text{for}\ f\in\Fock^p.
\]
Moreover, if $\lim\limits_{|k|\to\infty}\mu(Q_k)=0,$ then the embedding is compact.
\item If $q<p$ and $(\mu(Q_k))\in\ell^{p/(p-q)}$,
 then the natural embedding of $\Fock^p$ into
$L^q(\C^n,e^{-q|w|^2/2}\,d\mu(w))$ is bounded and compact.
Moreover,
\[
\int_{\C^n}|f(w)|^q e^{-q|w|^2/2}\,d\mu(w)
\lesssim
\norm{(\mu(Q_k))}_{\ell^{p/(p-q)}}\norm{f}_p^q,\quad \text{for}\ f\in\Fock^p.
\]
\end{enumerate}
The constants depend only on $p,q$ and $n$.
\end{lemma}
\begin{proof}
Let $Q_k^*$ be a fixed concentric enlargement of $Q_k$ such that
$B(w,1)\subset Q_k^*$ for every $w\in Q_k$. By
\eqref{eq:local-submean}, we have
\[
\sup_{w\in Q_k}|f(w)|^q e^{-q|w|^2/2}
\lesssim
\left(\int_{Q_k^*}|f(w)|^p e^{-p|w|^2/2}\,dV(w)\right)^{q/p}.
\]
Set
\[
a_k=\int_{Q_k^*}|f(w)|^p e^{-p|w|^2/2}\,dV(w).
\]
Since the enlarged cubes have bounded overlap, we obtain
$\sum_{k\in\Z^{2n}}a_k\lesssim\norm{f}_p^p,$ and consequently,
\[
\int_{\C^n}|f(w)|^q e^{-q|w|^2/2}\,d\mu(w)\lesssim\sum_{k\in\Z^{2n}}\mu(Q_k)a_k^{q/p}.
\]

If $p\le q$, then
\[
\sum_{k\in\Z^{2n}}\mu(Q_k)a_k^{q/p}
\le\sup_{k\in\Z^{2n}}\mu(Q_k)
\left(\sum_{k\in\Z^{2n}}a_k\right)^{q/p}\lesssim\sup_{k\in\Z^{2n}}\mu(Q_k)\norm{f}_p^q.
\]
If $q<p$, applying H\"older's inequality with conjugate exponents
$p/(p-q)$ and $p/q$, we have
\[
\sum_{k\in\Z^{2n}}\mu(Q_k)a_k^{q/p}\lesssim
\left(\sum_{k\in\Z^{2n}}\mu(Q_k)^{p/(p-q)}
\right)^{(p-q)/p}\norm{f}_p^q.
\]
This gives the boundedness assertions.

To prove compactness, by Lemma~\ref{lem:gaussian}, Montel's theorem
and Fatou's lemma, it suffices to show that
\[
\lim_{j\to\infty}
\int_{\C^n}|f_j(w)|^q e^{-q|w|^2/2}\,d\mu(w)=0,
\]
where $(f_j)$ is a bounded sequence in $\Fock^p$ converging to
zero uniformly on compact subsets of $\C^n$.

For each fixed $R>0$, it follows from $\sup_k\mu(Q_k)<\infty$ that
\[
\lim_{j\to\infty}
\sum_{|k|\le R}\int_{Q_k}
|f_j(w)|^q e^{-q|w|^2/2}\,d\mu(w)=0.
\]
On the other hand, if $p\le q$, we have
\begin{equation}\label{e1}
    \sum_{|k|>R}\int_{Q_k}
|f_j(w)|^q e^{-q|w|^2/2}\,d\mu(w)
\lesssim
\norm{f_j}_p^q\sup_{|k|>R}\mu(Q_k).
\end{equation}
If $q<p$, we obtain
\begin{equation}\label{e2}
    \sum_{|k|>R}\int_{Q_k}
|f_j(w)|^q e^{-q|w|^2/2}\,d\mu(w)
\lesssim
\norm{f_j}_p^q
\left(\sum_{|k|>R}\mu(Q_k)^{p/(p-q)}
\right)^{(p-q)/p}.
\end{equation}
By the hypotheses and the boundedness of $(f_j)$ in $\Fock^p$,
the right-hand sides of \eqref{e1} and \eqref{e2} tend to zero uniformly in $j$ as
$R\to\infty$. Combining the above estimates proves the compactness of the embedding.
\end{proof}

\section{Boundedness and compactness}

In this section, we give the proof of
Theorem~\ref{thm:main-boundedness}. In particular, we show that the boundedness
of $T$ forces each composition symbol to be affine with a contractive
linear part. 

\begin{lemma}\label{lem:affine-rigidity}
Let $N\ge1$ and $0<p,q<\infty$. Suppose that $u_1,\ldots,u_N\in H(\mathbb{C}^n)$ are nonzero and
that $\varphi_1,\ldots,\varphi_N$ are pairwise distinct entire maps
from $\mathbb{C}^n$ into itself. Let $T$ be given by \eqref{eq:finite-sum}, if $T$ is bounded
from $\Fock^p$ to $\Fock^q$, then
\[
  \varphi_j(z)=A_j z+b_j,\quad \norm{A_j}\le1,\quad j=1,\ldots,N.
\]
\end{lemma}
\begin{proof}
Fix $j\in\{1,\ldots,N\}$ and $z\in\C^n$ such that
$\varphi_j(z)\ne\varphi_k(z)$ for every $k\ne j$.
Write $a_i=\varphi_i(z)$, $i=1,\ldots,N$, and set
\[
e_{jk}=\frac{a_j-a_k}{|a_j-a_k|},\qquad
f_{j,z}(w)=k_{a_j}(w)
\prod_{\substack{1\le k\le N\\k\ne j}}
\langle w-a_k,e_{jk}\rangle.
\]
By the definition of $f_{j,z}$, we have
\[
|f_{j,z}(a_j+\xi)|e^{-|a_j+\xi|^2/2}
\le e^{-|\xi|^2/2}(1+|\xi|)^{N-1}
\prod_{\substack{1\le k\le N\\k\ne j}}(1+|a_j-a_k|).
\]
Integrating the above inequality yields
\[
\norm{f_{j,z}}_p
\le C_{p,n,N}
\prod_{\substack{1\le k\le N\\k\ne j}}(1+|a_j-a_k|).
\]
Since $f_{j,z}(a_k)=0$ for every $k\ne j$, it follows from
Lemma~\ref{lem:gaussian}(ii) and the boundedness of $T$ that
\[
|u_j(z)|e^{(|\varphi_j(z)|^2-|z|^2)/2}
\prod_{\substack{1\le k\le N\\k\ne j}}
|\varphi_j(z)-\varphi_k(z)|=|(Tf_{j,z})(z)|e^{-|z|^2/2}\le\norm{T} \norm{f_{j,z}}_p.
\]
Consequently,
\begin{equation}\label{eq:individual-growth}
|u_j(z)|e^{(|\varphi_j(z)|^2-|z|^2)/2}
\prod_{\substack{1\le k\le N\\k\ne j}}
\frac{|\varphi_j(z)-\varphi_k(z)|}
{1+|\varphi_j(z)-\varphi_k(z)|}
\le C\norm{T}.
\end{equation}
Clearly, \eqref{eq:individual-growth} also holds whenever
$\varphi_j(z)=\varphi_k(z)$ for some $k\ne j$.

For each $1\le j<k\le N$, choose a coordinate function $h_{jk}$
of $\varphi_j-\varphi_k$ that is not identically zero. Then
\[
|h_{jk}(z)|\le|\varphi_j(z)-\varphi_k(z)|.
\]
Define
\[
H(z)=\left(\prod_{j=1}^N u_j(z)\right)
\left(\prod_{1\le j<k\le N}h_{jk}(z)^2\right).
\]
By the hypotheses, $H$ is not identically zero. In particular,
\eqref{eq:individual-growth} implies that $\norm{T}>0$.
Multiplying \eqref{eq:individual-growth} over $j=1,\ldots,N$
and taking logarithms, we obtain
\begin{equation}\label{eq:log-growth}
\log|H(z)|+\frac12\sum_{j=1}^N|\varphi_j(z)|^2
\le\frac N2|z|^2+C+\sum_{\substack{1\le j,k\le N\\j\ne k}}
\log(1+|\varphi_j(z)-\varphi_k(z)|).
\end{equation}
Here the logarithmic inequality is understood in the extended
sense at the zeros of $H$.

Using the inequalities
\[
\log(1+t)\le\varepsilon t^2+C_\varepsilon\ (t\ge0)\quad \text{and}\  \sum_{\substack{1\le j,k\le N\\j\ne k}}|a_j-a_k|^2
\le 2N\sum_{j=1}^N|a_j|^2, 
\]
with $\varepsilon=1/(8N)$, we deduce from \eqref{eq:log-growth} that
\begin{equation}\label{eq:quadratic-growth}
\log|H(z)|+\frac14\sum_{j=1}^N|\varphi_j(z)|^2
\le\frac N2|z|^2+C.
\end{equation}
Choose $a\in\C^n$ such that $H(a)\ne0$.
Averaging \eqref{eq:quadratic-growth} over the sphere
$a+r\mathbb{S}^{2n-1}$ and applying the submean inequality
to $\log|H|$ gives
\begin{equation}\label{eq:spherical-growth}
\sum_{j=1}^N\int_{\mathbb{S}^{2n-1}}
|\varphi_j(a+r\zeta)|^2\,d\sigma(\zeta)
\le 2Nr^2+C_a.
\end{equation}
For each $j$, write the Taylor expansion of $\varphi_j$ at $a$ as
\[
\varphi_j(a+\xi)
=\sum_{\alpha\in\mathbb{N}_0^n}c_{j,\alpha}\xi^\alpha,
\qquad c_{j,\alpha}\in\C^n.
\]
By the orthogonality of holomorphic monomials on
$\mathbb{S}^{2n-1}$, we have
\[
\int_{\mathbb{S}^{2n-1}}
|\varphi_j(a+r\zeta)|^2\,d\sigma(\zeta)=
\sum_{\alpha\in\mathbb{N}_0^n}
|c_{j,\alpha}|^2r^{2|\alpha|}
\int_{\mathbb{S}^{2n-1}}|\zeta^\alpha|^2\,d\sigma(\zeta).
\]
It follows from \eqref{eq:spherical-growth} that
$c_{j,\alpha}=0$ whenever $|\alpha|\ge2$.
Thus each $\varphi_j$ has the form
\[
\varphi_j(z)=A_jz+b_j.
\]

Now, we show that $\norm{A_j}\le1$.
For each $j=1,\ldots,N$, set
\[
H_j(z)=u_j(z)
\prod_{k=1}^{j-1}h_{kj}(z)
\prod_{k=j+1}^Nh_{jk}(z).
\]
Since the composition symbols are affine, it follows from
\eqref{eq:individual-growth} that
\begin{equation}\label{eq:affine-growth}
\log|H_j(z)|+\frac{|A_jz+b_j|^2-|z|^2}{2}
\le C+(N-1)\log(1+|z|).
\end{equation}
For the point $a$ chosen above, we have $H_j(a)\ne0$.
Fix $v\in\C^n$ and average \eqref{eq:affine-growth} over
the circle $z=a+re^{it}v$, $0\le t\le2\pi$.
By the submean inequality for $\log|H_j|$ and the vanishing
of the mixed terms in the quadratic expressions after integration, we obtain
\[
\frac{r^2}{2}\left(|A_jv|^2-|v|^2\right)
\le C_{a,v,j}+(N-1)\log(1+r).
\]
Dividing both sides by $r^2$ and letting $r\to\infty$, we get
$|A_jv|\le|v|.$ Since $v$ is arbitrary, it follows that
$\norm{A_j}\le1$.
\end{proof}

In several complex variables, two distinct affine maps may coincide on an affine
subspace of positive dimension. The following lemma shows that the
Gaussian weighted integral of an entire function can be controlled
by its integral over a set on which the composition symbols are
uniformly separated.

\begin{lemma}\label{lem:remove-collisions}
Let $n, N\ge 1$ and $\varphi_1,\ldots,\varphi_N$ be pairwise distinct affine maps on $\C^n$. For $\delta>0$, set
\[
G_\delta=\{z\in\C^n:
|\varphi_j(z)-\varphi_k(z)|\ge\delta,\ 
1\le j<k\le N\}.
\]
Then there exists $\delta>0$ such that for every $0<p<\infty$,
\begin{equation}\label{eq:remove-collisions}
\int_{\C^n}|g(z)|^p e^{-p|z|^2/2}\,dV(z)
\lesssim
\int_{G_\delta}|g(z)|^p e^{-p|z|^2/2}\,dV(z)
\end{equation}
for all $g\in H(\C^n)$. Here $\delta$ depends only on the
composition symbols, and the constant depends only on
$p,n$ and the composition symbols. Both integrals are understood
in the extended sense.
\end{lemma}

\begin{proof}
Write $\varphi_j(z)=A_jz+b_j$, for $j=1,\ldots,N$.
Choose a unit vector $e\in\C^n$ such that $(A_j-A_k)e\ne0$
whenever $A_j\ne A_k$. Such a choice is possible since a finite
union of proper linear subspaces cannot cover $\C^n$.
Choose $\delta>0$ such that $\delta<|b_j-b_k|$ for all
$1\le j<k\le N$ with $A_j=A_k$ and
\begin{equation}\label{e3}
\sum_{\substack{1\le j<k\le N\\A_j\ne A_k}}
\frac{2\delta}{|(A_j-A_k)e|}<\frac12.
\end{equation}

For each $z\in\C^n$ and each pair $j<k$ with $A_j\ne A_k$,
the Cauchy--Schwarz inequality gives
\[
|\varphi_j(z+te)-\varphi_k(z+te)|
\ge |(A_j-A_k)e||t-\tau_{jk}(z)|,\quad t\in\C,
\]
where
\[
\tau_{jk}(z)=-
\frac{\langle\varphi_j(z)-\varphi_k(z),(A_j-A_k)e\rangle}
{|(A_j-A_k)e|^2}.
\]
Consequently, if $\rho\in[1,2]$ lies outside the interval $\left[
|\tau_{jk}(z)|-\frac{\delta}{|(A_j-A_k)e|},
|\tau_{jk}(z)|+\frac{\delta}{|(A_j-A_k)e|}
\right]$, we have
\[
|\varphi_j(z+\rho e^{i\theta}e)
-\varphi_k(z+\rho e^{i\theta}e)|\ge\delta,\quad \theta\in[0,2\pi].
\]
By \eqref{e3}, the total length of these intervals
is less than $1/2$. Thus, there exists a measurable subset
$J_z\subset[1,2]$ of length at least $1/2$ such that
$z+\rho e^{i\theta}e\in G_\delta$ for every $\rho\in J_z$
and $\theta\in[0,2\pi]$.

For any $g\in H(\C^n)$, consider the entire function
\[
h_z(t)=g(z+te)
\exp\left(-t\langle e,z\rangle-\frac{|z|^2}{2}\right),
\qquad t\in\C.
\]
Since
\[
|h_z(t)|^p
=|g(z+te)|^p e^{-p|z+te|^2/2}e^{p|t|^2/2},
\]
applying the submean inequality to $|h_z|^p$ gives for every
$\rho\in J_z$,
\[
|g(z)|^p e^{-p|z|^2/2}
\lesssim
\int_0^{2\pi}
|g(z+\rho e^{i\theta}e)|^p
e^{-p|z+\rho e^{i\theta}e|^2/2}\,d\theta.
\]
Integrating over $J_z$, using $|J_z|\ge1/2$ and
$z+\rho e^{i\theta}e\in G_\delta$, we obtain
\[
|g(z)|^p e^{-p|z|^2/2}
\lesssim
\int_{1\le|t|\le2}
\mathbf{1}_{G_\delta}(z+te)
|g(z+te)|^p e^{-p|z+te|^2/2}\,dA(t),
\]
where $dA$ denotes Lebesgue measure on $\C$.

Finally, integrating over $\C^n$ and applying Tonelli's theorem
together with the translation invariance of Lebesgue measure,
we have
\[
\int_{\C^n}|g(z)|^p e^{-p|z|^2/2}\,dV(z)
\lesssim
\int_{G_\delta}|g(z)|^p e^{-p|z|^2/2}\,dV(z).
\]
\end{proof}

\begin{lemma}\label{lem:local-recovery}
Let $0<p<\infty$. Suppose that $u_1,\ldots,u_N\in H(\mathbb{C}^n)$ are nonzero and
that $\varphi_1,\ldots,\varphi_N$ are pairwise distinct entire maps
from $\mathbb{C}^n$ into itself. Let $T$ be given by \eqref{eq:finite-sum},
and $G_\delta$ be as in Lemma~\ref{lem:remove-collisions}.
For each $j=1,\ldots,N$, set
\[
m_j(z)=|u_j(z)|e^{(|\varphi_j(z)|^2-|z|^2)/2},
\qquad z\in\C^n.
\]
Then for every $z\in G_\delta$,
\begin{equation}\label{eq:local-recovery}
m_j(z)^p\lesssim \int_{B(\varphi_j(z),1)}
|(Tk_w)(z)|^p e^{-p|z|^2/2}\,dV(w),
\end{equation}
where the constant depends only on $p,n,N$ and $\delta$.
\end{lemma}
\begin{proof}
Fix $z\in G_\delta$ and $j\in\{1,\ldots,N\}$, and write
$a_i=\varphi_i(z)$ for $i=1,\ldots,N$. Consider the entire function
\[
H(\zeta)=e^{-\langle\zeta,a_j\rangle-(|a_j|^2+|z|^2)/2}
\overline{(TK_{a_j+\zeta})(z)},
\qquad \zeta\in\C^n.
\]
By the definition of $T$, we have
\[
H(\zeta)=\sum_{i=1}^N c_i e^{\langle\zeta,a_i-a_j\rangle},
\]
where $c_i=\overline{u_i(z)}
e^{\langle a_j,a_i\rangle-(|a_j|^2+|z|^2)/2}.$ In particular, $|c_j|=m_j(z)$. Moreover, a direct calculation gives
\begin{equation}\label{eq:gaussian-cancellation}
|H(\zeta)|e^{-|\zeta|^2/2}
=|(Tk_{a_j+\zeta})(z)|e^{-|z|^2/2}.
\end{equation}

For each $i\ne j$, define
\[
e_i=\frac{a_i-a_j}{|a_i-a_j|},\qquad
L_i=I-\frac{1}{|a_i-a_j|}D_{e_i},
\]
where $D_e$ denotes the complex directional derivative given by $D_e H(\zeta)=
\left.\frac{d}{dt}H(\zeta+te)\right|_{t=0}.$
Since $D_{e_i}e^{\langle\zeta,a_i-a_j\rangle}
=|a_i-a_j|e^{\langle\zeta,a_i-a_j\rangle},$ the operator $L_i$ annihilates the $i$th exponential term and
acts as the identity on constant functions. By the commutativity
of these differential operators, we obtain
\[
c_j=\left[\left(
\prod_{\substack{1\le i\le N\\i\ne j}}L_i
\right)H\right](0).
\]
Since $|e_i|=1$ and $|a_i-a_j|\ge\delta$ for every $i\ne j$,
Cauchy's estimates yield
\[
|c_j|\le C\sup_{\zeta\in B(0,1/2)}|H(\zeta)|,
\]
where $C$ depends only on $n,N$ and $\delta$.
Applying the submean inequality to $|H|^p$, we obtain
\[
|c_j|^p\lesssim\int_{B(0,1)}|H(\zeta)|^p\,dV(\zeta).
\]
Combining this estimate with \eqref{eq:gaussian-cancellation}
and using the boundedness of $e^{p|\zeta|^2/2}$ on $B(0,1)$,
we deduce that
\[
m_j(z)^p\lesssim
\int_{B(\varphi_j(z),1)}
|(Tk_w)(z)|^p e^{-p|z|^2/2}\,dV(w).
\]
\end{proof}

We now turn to the proof of Theorem~\ref{thm:main-boundedness}.

\begin{proof}[Proof of Theorem~\ref{thm:main-boundedness}]
Since a finite sum of bounded (respectively, compact) operators is
bounded (respectively, compact), it suffices to prove the converse
implications and the norm comparison.

Suppose first that $T:\Fock^p\to\Fock^q$ is bounded.
By Lemma~\ref{lem:affine-rigidity}, each composition symbol is of the form
\[
\varphi_j(z)=A_jz+b_j,\qquad \norm{A_j}\le1,\quad j=1,\ldots,N.
\]
Let $G_\delta$ be the set given in Lemma~\ref{lem:remove-collisions}.
Fix $j$ and define a positive Borel measure by
\begin{equation}\label{eq:restricted-measure}
\mu_j(E)=\int_{G_\delta\cap\varphi_j^{-1}(E)}
|u_j(z)|^q e^{q(|\varphi_j(z)|^2-|z|^2)/2}\,dV(z).
\end{equation}
Put
\[
Q_0^*=[-3/2,3/2)^{2n},\qquad Q_k^*=k+Q_0^*,
\quad k\in\Z^{2n}.
\]
Clearly, $B(w,1)\subset Q_k^*$ for every $w\in Q_k$.
It follows from Lemma~\ref{lem:local-recovery} that
\begin{equation}\label{eq:mass-bound}
\mu_j(Q_k)\lesssim
\int_{Q_k^*}\int_{G_\delta\cap\varphi_j^{-1}(Q_k)}
|(Tk_w)(z)|^q e^{-q|z|^2/2}\,dV(z)\,dV(w)
\lesssim\int_{Q_k^*}\norm{Tk_w}_q^q\,dV(w).
\end{equation}
Since $\norm{k_w}_p=1$, it follows that
\begin{equation}\label{e4}
\sup_{k\in\Z^{2n}}\mu_j(Q_k)\lesssim\norm{T}^q. 
\end{equation}

For the case $q<p$, we need a stronger estimate.
Let $(\lambda_k)_{k\in\Z^{2n}}$ be a finitely supported sequence
of complex numbers and let $(\varepsilon_k)$ be independent
Rademacher random variables. Since the sets
$G_\delta\cap\varphi_j^{-1}(Q_k)$ are pairwise disjoint, by \eqref{eq:mass-bound}, Khintchine's inequality
and Lemma~\ref{lem:gaussian}(iii), we have
\[
\begin{aligned}
\sum_{k\in\Z^{2n}}|\lambda_k|^q\mu_j(Q_k)
&\lesssim\int_{Q_0^*}\int_{\C^n}
\left(\sum_{k\in\Z^{2n}}|\lambda_k(Tk_{k+a})(z)|^2\right)^{q/2}
e^{-q|z|^2/2}\,dV(z)\,dV(a)\\
&\lesssim\int_{Q_0^*}\mathbb{E}
\left\lVert T\left(\sum_{k\in\Z^{2n}}
\varepsilon_k\lambda_k k_{k+a}\right)\right\rVert_q^q\,dV(a)\lesssim\norm{T}^q
\left(\sum_{k\in\Z^{2n}}|\lambda_k|^p\right)^{q/p}.
\end{aligned}
\]
Consequently,
\begin{equation}\label{eq:sequence-bound}
\left(\sum_{k\in\Z^{2n}}\mu_j(Q_k)^{p/(p-q)}
\right)^{(p-q)/p}\lesssim\norm{T}^q.
\end{equation}

On the other hand, by Lemma~\ref{lem:remove-collisions} and \eqref{eq:restricted-measure}, we obtain
\begin{equation}\label{eq:restricted-embedding}
\norm{W_{u_j,\varphi_j}f}_q^q
\lesssim\int_{G_\delta}|u_j(z)f(\varphi_j(z))|^q e^{-q|z|^2/2}\,dV(z)
=\int_{\C^n}|f(w)|^q e^{-q|w|^2/2}\,d\mu_j(w).
\end{equation}
Combining \eqref{e4}--\eqref{eq:restricted-embedding} with Lemma~\ref{lem:embedding},
we conclude that
\[
\norm{W_{u_j,\varphi_j}f}_q^q
\lesssim\norm{T}^q\norm{f}_p^q.
\]
Therefore, each $W_{u_j,\varphi_j}$ is bounded from $\Fock^p$ to
$\Fock^q$. Moreover,
\[
\sum_{j=1}^N\norm{W_{u_j,\varphi_j}}_{\Fock^p\to\Fock^q}
\lesssim\norm{T}_{\Fock^p\to\Fock^q}.
\]
The reverse estimate follows from the finite quasi-triangle
inequality in $\Fock^q$. This proves (i) and
\eqref{eq:operator-norm-comparison}.

We next prove compactness. Suppose that $p\le q$ and $T:\Fock^p\to\Fock^q$ is compact. Since $\norm{k_w}_p=1$
and $k_w$ converges to zero uniformly on compact subsets of
$\C^n$ as $|w|\to\infty$, we obtain
\begin{equation}\label{eq:kernel-vanishing}
\lim_{|w|\to\infty}\norm{Tk_w}_q=0.
\end{equation}
It follows from \eqref{eq:mass-bound} that
\[
\lim_{|k|\to\infty}\mu_j(Q_k)=0,\qquad j=1,\ldots,N.
\]
By Lemma~\ref{lem:embedding}(i), the natural embedding of
$\Fock^p$ into $L^q(\C^n,e^{-q|w|^2/2}\,d\mu_j(w))$
is compact. If $q<p$, boundedness of $T$ already yields
\eqref{eq:sequence-bound}. Hence, the same embedding is compact
by Lemma~\ref{lem:embedding}(ii).

In either case, it follows from \eqref{eq:restricted-embedding} that $W_{u_j,\varphi_j}:\Fock^p\to\Fock^q$ is compact for every
$j=1,\ldots,N$. This proves (ii).

In particular, when $q<p$, boundedness of $T$ implies compactness
of every $W_{u_j,\varphi_j}$, we therefore have $T$ is compact. The converse is immediate. This gives (iii).
\end{proof}

By the Lemma \ref{lem:embedding} and the proof of Theorem \ref{thm:main-boundedness}, we have the following corollary.

\begin{corollary}\label{cor:full-pullback}
Let $0<p,q<\infty$ and $T$ satisfy the hypotheses of
Theorem~\ref{thm:main-boundedness}. For each $j=1,\ldots,N$,
define a positive Borel measure on $\C^n$ by
\[
\nu_{j,q}(E)=\int_{\varphi_j^{-1}(E)}
|u_j(z)|^q e^{q(|\varphi_j(z)|^2-|z|^2)/2}\,dV(z)
\]
for every Borel set $E\subset\C^n$. Then the following assertions hold:
\begin{enumerate}
\item If $p\le q$, then $T:\Fock^p\to\Fock^q$
is bounded if and only if $\sup_{k\in\Z^{2n}}\nu_{j,q}(Q_k)<\infty,\ j=1,\ldots,N.$ Moreover, $T$ is compact if and only if it is bounded and $\lim_{|k|\to\infty}\nu_{j,q}(Q_k)=0,\ j=1,\ldots,N.$
\item If $q<p$, then $T:\Fock^p\to\Fock^q$ is bounded, or equivalently
compact, if and only if $\bigl(\nu_{j,q}(Q_k)\bigr)_{k\in\Z^{2n}}
\in\ell^{p/(p-q)},\ j=1,\ldots,N.$
\end{enumerate}
\end{corollary}

\section{Schatten class}

In this section, we provide the proof of
Theorem~\ref{thm:main-schatten}. To this end, we first obtain a
Schatten class criterion for finite sums of evaluation operators
with uniformly separated evaluation points, using Gaussian
localization and a trace inequality for block operators. Throughout this section, we work on $\Fock^2$ and set
$d\lambda(w)=\pi^{-n}\,dV(w)$.
We write
\[
  \kappa(v,w)=\exp\bigl(\langle v,w\rangle-|v|^2/2-|w|^2/2\bigr).
\]
Let $V:\Fock^2\to L^2(\lambda)$ be the isometry
$(Vf)(w)=f(w)e^{-|w|^2/2}$. Then
\[
  (V^*F)(z)=\int_{\C^n}F(w)e^{\langle z,w\rangle-|w|^2/2}\,d\lambda(w).
\]
Recall that $Q_k=k+[-1/2,1/2)^{2n},\ k\in\Z^{2n}.$ Set $\iota(w)$ denotes the unique index such that $w\in Q_{\iota(w)}$.

Let $(X,\nu)$ be a $\sigma$-finite measure space. For each $j=1,\ldots,N$, let $b_j:X\to\C$ and
$\psi_j:X\to\C^n$ be measurable maps. For $f\in\Fock^2$, define $S_jf$ and $Sf$ on $X$ by
\begin{equation}\label{eq:evaluation-maps}
S_jf(x)=b_j(x)\langle f,k_{\psi_j(x)}\rangle,\qquad
Sf=\sum_{j=1}^N S_jf.
\end{equation}
For each $j$ and $k$, set
\begin{equation}\label{eq:evaluation-mass}
  b_{j,k}^2=\int_{\{x:\psi_j(x)\in Q_k\}}|b_j(x)|^2\,d\nu(x).
\end{equation}

\begin{lemma}\label{lem:cube-recovery}
Let $n,N\ge1$, $\delta>0$ and $J$ be a nonempty subset of
$\{1,\ldots,N\}$. Assume that $(v_i)_{i\in J}$ is a $\delta$-separated family of points in $\C^n$. For any family of complex numbers $(c_i)_{i\in J}$, set $F(w)=\sum_{i\in J}c_i\kappa(v_i,w).$ Then, for every $k\in\Z^{2n}$ and $j\in J$ with $v_j\in Q_k$,
\begin{equation}\label{eq:cube-recovery}
|c_j|^2\lesssim \int_{Q_k}|F(w)|^2\,d\lambda(w),
\end{equation}
where the constant depends only on $n,N$ and $\delta$.
\end{lemma}

\begin{proof}
Define an entire function $H$ on $\C^n$ by
\[
H(\zeta)=\sum_{i\in J}d_i e^{\langle\zeta,v_i-v_j\rangle},
\]
where $d_i=\overline{c_i}e^{\langle k,v_i\rangle-(|v_i|^2+|k|^2)/2},\ i\in J.$ Since $v_j\in Q_k$, we have $|v_j-k|^2\le n/2$, and consequently,
\[
|d_j|=|c_j|e^{-|v_j-k|^2/2}\ge e^{-n/4}|c_j|.
\]

For each $i\in J\setminus\{j\}$, define
\[
e_i=\frac{v_i-v_j}{|v_i-v_j|},\qquad
L_i=I-\frac{D_{e_i}}{|v_i-v_j|},
\]
where $D_{e_i}$ denotes the complex directional derivative in
the direction $e_i$. As in the proof of Lemma~\ref{lem:local-recovery},
each $L_i$ annihilates the corresponding exponential term and
acts as the identity on constant functions. Hence
\[
d_j=\left[\left(\prod_{i\in J\setminus\{j\}}L_i\right)H\right](0).
\]
Since $|v_i-v_j|\ge\delta$ for $i\ne j$, by Cauchy's estimates and the submean inequality for $|H|^2$, we obtain
\[
|d_j|^2\lesssim
\sup_{\zeta\in B(0,1/8)}|H(\zeta)|^2
\lesssim\int_{B(0,1/4)}|H(\zeta)|^2\,d\lambda(\zeta).
\]

On the other hand, by the definitions of $F$ and $H$, we have
\[
|H(\zeta)|e^{-|\zeta|^2/2}
=|F(k+\zeta)|e^{\operatorname{Re}\langle\zeta,k-v_j\rangle}.
\]
Since $|k-v_j|\le\sqrt{n/2}$, it follows that
\[
|H(\zeta)|\lesssim|F(k+\zeta)|,
\qquad \zeta\in B(0,1/4).
\]
Combining the preceding estimates and using
$k+B(0,1/4)\subset Q_k$ yields
\[
|c_j|^2\lesssim
\int_{B(0,1/4)}|F(k+\zeta)|^2\,d\lambda(\zeta)
\le\int_{Q_k}|F(w)|^2\,d\lambda(w).
\]
\end{proof}

\begin{lemma}\label{lem:gaussian-blocks}
Let $0<r<\infty$, and let $a:X\to\C$ and $\psi:X\to\C^n$
be measurable. For $k\in\Z^{2n}$, set
\[
X_k=\{x\in X:\psi(x)\in Q_k\},\qquad
b_k^2=\int_{X_k}|a(x)|^2\,d\nu(x).
\]
Assume that $(b_k)_{k\in\Z^{2n}}\in\ell^r$.
For $k,h\in\Z^{2n}$, the integral operator
$B_{k,h}:L^2(Q_{k+h},\lambda)\to L^2(X_k,\nu)$ with kernel
$a(x)\kappa(\psi(x),w)$ satisfies
\begin{equation}\label{eq:gaussian-block-bound}
\norm{B_{k,h}}_{S_r}\le C_r e^{-c_r|h|^2}b_k.
\end{equation}
Moreover, the integral operator
\[
BF(x)=a(x)\int_{\C^n}\kappa(\psi(x),w)F(w)\,d\lambda(w)
\]
belongs to $S_r(L^2(\lambda),L^2(\nu))$ and satisfies
\begin{equation}\label{eq:gaussian-full-bound}
\norm{B}_{S_r}^r\le C_r\sum_{k\in\Z^{2n}}b_k^r.
\end{equation}
Furthermore, for every $L\ge1$,
\begin{equation}\label{eq:gaussian-tail-bound}
\norm{B-B^{(L)}}_{S_r}^r
\le C_r e^{-c_rL^2}\sum_{k\in\Z^{2n}}b_k^r,
\end{equation}
where $B^{(L)}=\sum_{\substack{h\in\Z^{2n}\\\norm{h}_\infty\le L}}
\bigoplus_{k\in\Z^{2n}}B_{k,h}$. The constants
$C_r$ and $c_r$ depend only on $n$ and $r$.
\end{lemma}

\begin{proof}
Write $\psi(x)=k+t$ and $w=k+h+s$, where $t,s\in Q_0$.
By unitary transformations on the domain and range spaces, we may replace the kernel of $B_{k,h}$ by
\[
a(x)e^{-|h|^2/2}
e^{\langle t,h\rangle-|t|^2/2}
e^{-\operatorname{Re}\langle h,s\rangle-|s|^2/2}
e^{\langle t,s\rangle}.
\]
Expanding the last factor as
\[
e^{\langle t,s\rangle}
=\sum_{\alpha\in\mathbb{N}_0^n}
\frac{t^\alpha\overline{s}^{\alpha}}{\alpha!},
\]
we define
\[
R_\alpha F(x)=
\frac{a(x)t^\alpha}{\alpha!}
e^{-|h|^2/2+\langle t,h\rangle-|t|^2/2}
\int_{Q_0}e^{-\operatorname{Re}\langle h,s\rangle-|s|^2/2}
\overline{s}^{\alpha}F(s)\,d\lambda(s).
\]
Clearly, $R_\alpha$ has rank at most one.
Since $|t|,|s|\le\sqrt{n/2}$ and
$|t_\nu|,|s_\nu|\le1/\sqrt{2}$ for $\nu=1,\ldots,n$, we have
\begin{equation}\label{eq:rank-one-bound}
\norm{R_\alpha}_{S_r}=\norm{R_\alpha}_{\mathrm{op}}
\lesssim b_k e^{-|h|^2/2+\sqrt{2n}|h|}
\frac{2^{-|\alpha|}}{\alpha!}.
\end{equation}
Since $b_k<\infty$ by assumption, the exponential expansion converges in the
Hilbert--Schmidt norm to the transformed operator. Furthermore, noting that $\sum_{\alpha\in\mathbb{N}_0^n}
\left(\frac{2^{-|\alpha|}}{\alpha!}\right)^r<\infty$ for every $r>0$, applying the $r$-triangle inequality for
$0<r\le1$ and the usual triangle inequality for $r>1$, we obtain
\[
\norm{B_{k,h}}_{S_r}
\lesssim b_k e^{-|h|^2/2+\sqrt{2n}|h|}
\lesssim b_k e^{-c_r|h|^2}.
\]
This proves \eqref{eq:gaussian-block-bound}.

For each fixed $h\in\Z^{2n}$, the sets $Q_{k+h}$ are pairwise
disjoint, and so are the sets $X_k$. Thus, setting
$B_h=\bigoplus_{k\in\Z^{2n}}B_{k,h}$, we have
\[
\norm{B_h}_{S_r}^r
=\sum_{k\in\Z^{2n}}\norm{B_{k,h}}_{S_r}^r
\lesssim e^{-c_r|h|^2}\sum_{k\in\Z^{2n}}b_k^r.
\]
By the convergence of the Gaussian series and the corresponding
triangle inequalities in $S_r$, the series
$\sum_{h\in\Z^{2n}}B_h$ converges in $S_r$ and satisfies
\begin{equation}\label{e5}
\left\lVert\sum_{h\in\Z^{2n}}B_h\right\rVert_{S_r}^r
\lesssim\sum_{k\in\Z^{2n}}b_k^r. 
\end{equation}
Moreover, since $\sum_{\substack{h\in\Z^{2n}\\\norm{h}_\infty>L}}
e^{-c_r|h|^2}\lesssim e^{-c_rL^2/2},$ the same argument gives
\begin{equation}\label{e6}
    \left\lVert
\sum_{\substack{h\in\Z^{2n}\\\norm{h}_\infty>L}}B_h
\right\rVert_{S_r}^r
\lesssim e^{-c_rL^2}\sum_{k\in\Z^{2n}}b_k^r.
\end{equation}

Finally, since
$\norm{\kappa(\psi(x),\cdot)}_{L^2(\lambda)}=1$, $BF(x)$ is absolutely convergent for
every $F\in L^2(\lambda)$ and almost every $x\in X$.
For $x\in X_k$, we have
\[
B^{(L)}F(x)=a(x)
\int_{\bigcup_{\norm{h}_\infty\le L}Q_{k+h}}
\kappa(\psi(x),w)F(w)\,d\lambda(w).
\]
By the dominated convergence theorem,
$B^{(L)}F(x)\to BF(x)$ almost everywhere as $L\to\infty$.
Together with the operator norm convergence of the above series,
which implies that 
\[
B=\sum_{h\in\Z^{2n}}B_h,\qquad B-B^{(L)}
=\sum_{\substack{h\in\Z^{2n}\\\norm{h}_\infty>L}}B_h.
\]
Combining \eqref{e5} and \eqref{e6}, we obtain
\eqref{eq:gaussian-full-bound} and \eqref{eq:gaussian-tail-bound}.
\end{proof}

The following lemma provides a block estimate for the case $0<r<2$.

\begin{lemma}\label{lem:row-width}
Let $\mathcal{H}$ and $\mathcal{K}$ be Hilbert spaces with countable
orthogonal decompositions $\mathcal{H}=\bigoplus_{k\in I}\mathcal{H}_k,\ \mathcal{K}=\bigoplus_{\eta\in J}\mathcal{K}_\eta,$ and set $P_k$ and $Q_\eta$ denote the corresponding orthogonal
projections, respectively. Let $0<r<2$ and
$A\in S_r(\mathcal{H},\mathcal{K})$.
Assume that there exists an integer $M\ge1$ such that $\#\{k\in I:Q_\eta AP_k\ne0\}\le M,$ for $\eta\in J.$ Then
\begin{equation}\label{eq:row-width}
\sum_{k\in I}\norm{AP_k}_{S_r}^r
\le M^{1-r/2}\norm{A}_{S_r}^r.
\end{equation}
\end{lemma}

\begin{proof}
Let $s=r/2\in(0,1)$. For any finite subset $F\subset I$, put
\[
P_F=\sum_{k\in F}P_k,\qquad
C=(AP_F)^*(AP_F),\qquad
D=\sum_{k\in F}P_kA^*AP_k.
\]
By assumption and the Cauchy--Schwarz inequality, for every $f\in\mathcal{H}$,
\[
\begin{aligned}
\langle Cf,f\rangle
&=\sum_{\eta\in J}
\left\lVert\sum_{k\in F}Q_\eta AP_kf\right\rVert^2\le M\sum_{\eta\in J}\sum_{k\in F}\norm{Q_\eta AP_kf}^2\\
&=M\sum_{k\in F}\norm{AP_kf}^2
=M\langle Df,f\rangle.
\end{aligned}
\]
Consequently, $C\le MD$. By the ideal property of Schatten classes,
$AP_F,AP_k\in S_r$, and hence $C,D\in S_s$.
In particular, both $C$ and $D$ are trace class.

Since $t\mapsto t^{s-1}$ is operator monotone decreasing
on $(0,\infty)$, we have
\[
(C+\varepsilon I_{\mathcal{H}})^{s-1}
\ge M^{s-1}(D+\varepsilon I_{\mathcal{H}})^{s-1},
\qquad \varepsilon>0.
\]
Multiplying on the left and right by $C^{1/2}$ and taking traces, we obtain
\[
\begin{aligned}
\operatorname{Tr}\big[C(C+\varepsilon I_{\mathcal{H}})^{s-1}\big]
&\ge M^{s-1}
\operatorname{Tr}\big[C(D+\varepsilon I_{\mathcal{H}})^{s-1}\big]=M^{s-1}
\operatorname{Tr}\big[D(D+\varepsilon I_{\mathcal{H}})^{s-1}\big].
\end{aligned}
\]
The last equality holds since $(D+\varepsilon I_{\mathcal{H}})^{s-1}$
is block diagonal and $C$ and $D$ have the same diagonal blocks.
Letting $\varepsilon\downarrow0$ and applying the monotone
convergence theorem gives $\operatorname{Tr}D^s\le M^{1-s}\operatorname{Tr}C^s$. Therefore,
\[
\sum_{k\in F}\norm{AP_k}_{S_r}^r
=\operatorname{Tr}D^s
\le M^{1-r/2}\norm{AP_F}_{S_r}^r
\le M^{1-r/2}\norm{A}_{S_r}^r.
\]
Taking the supremum over all finite subsets $F$ of $I$, we obtain \eqref{eq:row-width}.
\end{proof}

\begin{theorem}\label{thm:evaluation-schatten}
Let $S_j$ and $S$ be defined by \eqref{eq:evaluation-maps},
and let $b_{j,k}$ be given by \eqref{eq:evaluation-mass}.
Assume that there exists $\delta>0$ such that
\begin{equation}\label{eq:separation}
|\psi_i(x)-\psi_j(x)|\ge\delta,\qquad 1\le i<j\le N,
\end{equation}
for $\nu$-almost every $x\in X$. Then, for every $0<r<\infty$,
the following conditions are equivalent:
\begin{enumerate}
\item $S\in S_r(\Fock^2,L^2(\nu))$;
\item $S_j\in S_r(\Fock^2,L^2(\nu))$ for $j=1,\ldots,N$;
\item $(b_{j,k})_{k\in\Z^{2n}}\in\ell^r$ for $j=1,\ldots,N$.
\end{enumerate}
Moreover, 
\begin{equation}\label{eq:evaluation-comparison}
\norm{S}_{S_r}^r
\asymp\sum_{j=1}^N\norm{S_j}_{S_r}^r
\asymp\sum_{j=1}^N\sum_{k\in\Z^{2n}}b_{j,k}^r,
\end{equation}
where the constants depend only on $n,N,r$ and $\delta$.
For $N=1$, the separation condition is vacuous, and the constants depend only on $n$ and $r$.
\end{theorem}

\begin{proof}
Suppose first that (iii) holds. By Lemma~\ref{lem:gaussian-blocks},
the integral operator with kernel $b_j(x)\kappa(\psi_j(x),w)$
belongs to $S_r(L^2(\lambda),L^2(\nu))$. Composing this operator
with the isometry $V$, we obtain
\begin{equation}\label{e9}
    \norm{S_j}_{S_r}^r
\lesssim\sum_{k\in\Z^{2n}}b_{j,k}^r,
\qquad j=1,\ldots,N.
\end{equation}
Thus (iii) implies (ii). 

Moreover, by the finite sum inequality
for Schatten classes,
\begin{equation}\label{e10} \norm{S}_{S_r}^r\lesssim\sum_{j=1}^N\norm{S_j}_{S_r}^r,
\end{equation}
which proves that (ii) implies (i).

It remains to prove that (i) implies (iii).
Suppose that $S\in S_r(\Fock^2,L^2(\nu))$.
We first consider the case $r\ge2$.
For almost every $x\in X$ with $\psi_j(x)\in Q_k$,
Lemma~\ref{lem:cube-recovery} gives
\[
|b_j(x)|^2
\lesssim\int_{Q_k}|(Sk_w)(x)|^2\,d\lambda(w).
\]
Integrating over $\{x\in X:\psi_j(x)\in Q_k\}$, we have
\begin{equation}\label{eq:cell-mass-bound}
b_{j,k}^2\lesssim
\int_{Q_k}\norm{Sk_w}_{L^2(\nu)}^2\,d\lambda(w).
\end{equation}
Since all $Q_k$ have the same finite measure,
Jensen's inequality and the trace formula for the Berezin
transform (see the proof of Lemma~4.1 in \cite{ChoIsralowitzJoo}) yield
\begin{align}
\sum_{j=1}^N\sum_{k\in\Z^{2n}}b_{j,k}^r
&\lesssim\int_{\C^n}\norm{Sk_w}_{L^2(\nu)}^r\,d\lambda(w)\le\int_{\C^n}
\langle(S^*S)^{r/2}k_w,k_w\rangle\,d\lambda(w)\nonumber\\
&=\operatorname{Tr}(S^*S)^{r/2}
=\norm{S}_{S_r}^r.\label{e7}
\end{align}

Now suppose that $0<r<2$.
By the $\sigma$-finiteness of $\nu$, choose increasing measurable
sets $E_m$ exhausting $X$ up to a null set such that
\begin{equation}\label{eq:exhaustion}
\nu(E_m)<\infty,\qquad
|b_j(x)|+|\psi_j(x)|\le m,\qquad
x\in E_m,\quad j=1,\ldots,N.
\end{equation}
For each $m$, set $B=\mathbf{1}_{E_m}SV^*$ and
\[
(b_{j,k}^{(m)})^2
=\int_{E_m\cap\{\psi_j\in Q_k\}}|b_j(x)|^2\,d\nu(x),
\qquad
\mathcal{M}_m=\sum_{j=1}^N\sum_{k\in\Z^{2n}}(b_{j,k}^{(m)})^r.
\]
By \eqref{eq:exhaustion}, we have $\mathcal{M}_m<\infty$.
Furthermore, the ideal property gives
$\norm{B}_{S_r}\le\norm{S}_{S_r}$.

For an integer $L\ge1$, let $B_0$ be the integral operator
with kernel
\begin{equation}\label{eq:near-kernel}
K_0(x,w)=\mathbf{1}_{E_m}(x)
\sum_{j=1}^N b_j(x)\kappa(\psi_j(x),w)
\mathbf{1}_{\{\norm{\iota(\psi_j(x))-\iota(w)}_\infty\le L\}}.
\end{equation}
Put $R=B-B_0$. It follows from Lemma~\ref{lem:gaussian-blocks}
that
\begin{equation}\label{eq:remainder}
\norm{R}_{S_r}^r\lesssim e^{-cL^2}\mathcal{M}_m,
\end{equation}
where the constants are independent of $m$ and $L$.
In particular, $B_0\in S_r$.

Partition $E_m$ according to the values of
$(\iota(\psi_1(x)),\ldots,\iota(\psi_N(x)))$.
Under these orthogonal decompositions, each block row of $B_0$
contains at most $M_L=N(2L+1)^{2n}$ nonzero blocks.
Hence, by Lemma~\ref{lem:row-width},
\begin{equation}\label{eq:near-block-bound}
\sum_{k\in\Z^{2n}}\norm{B_0P_k}_{S_r}^r
\le M_L^{1-r/2}\norm{B_0}_{S_r}^r,
\end{equation}
where $P_k$ denotes the orthogonal projection onto
$L^2(Q_k,\lambda)$.

For $x\in E_m$, the indices selected by the indicator function
in \eqref{eq:near-kernel} are independent of $w\in Q_k$ and include
$j$ whenever $\psi_j(x)\in Q_k$.
Consequently, Lemma~\ref{lem:cube-recovery} gives
\[
|b_j(x)|^2
\lesssim\int_{Q_k}|K_0(x,w)|^2\,d\lambda(w),
\qquad x\in E_m\cap\{\psi_j\in Q_k\},
\]
where the constant is independent of $m$ and $L$.
Integrating in $x$ and summing over $j$, we obtain
\[
\sum_{j=1}^N(b_{j,k}^{(m)})^2
\lesssim\int_{E_m}\int_{Q_k}|K_0(x,w)|^2\,d\lambda(w)\,d\nu(x)
=\norm{B_0P_k}_{S_2}^2.
\]
Since $0<r<2$, the finite dimensional norm comparison and
\eqref{eq:near-block-bound} yield
\begin{equation}\label{eq:mass-absorption}
\mathcal{M}_m
\lesssim\sum_{k\in\Z^{2n}}\norm{B_0P_k}_{S_2}^r\le\sum_{k\in\Z^{2n}}\norm{B_0P_k}_{S_r}^r\le M_L^{1-r/2}\norm{B_0}_{S_r}^r.
\end{equation}
It follows from \eqref{eq:remainder} and \eqref{eq:mass-absorption} that
\[
\mathcal{M}_m
\lesssim M_L^{1-r/2}
\left(\norm{S}_{S_r}^r+e^{-cL^2}\mathcal{M}_m\right).
\]
Since $M_L^{1-r/2}e^{-cL^2}\to0$ as $L\to\infty$, we may fix $L$,
independently of $m$, such that the coefficient of $\mathcal{M}_m$
on the right-hand side is at most $1/2$. Thus
\[
\mathcal{M}_m\lesssim\norm{S}_{S_r}^r.
\]
Letting $m\to\infty$ and applying the monotone convergence theorem,
we have
\begin{equation}\label{e8}
    \sum_{j=1}^N\sum_{k\in\Z^{2n}}b_{j,k}^r
\lesssim\norm{S}_{S_r}^r.
\end{equation}
Combining \eqref{e7} and \eqref{e8}, we obtain (iii). It follows from \eqref{e9}, \eqref{e10}, \eqref{e7} and \eqref{e8} that \eqref{eq:evaluation-comparison} holds.
\end{proof}

We now apply Theorem~\ref{thm:evaluation-schatten} to prove
Theorem~\ref{thm:main-schatten}.

\begin{proof}[Proof of Theorem~\ref{thm:main-schatten}]
If $W_{u_j,\varphi_j}\in S_r$ for every $j=1,\ldots,N$,
then $T\in S_r$ and
\[
\norm{T}_{S_r}^r
\lesssim\sum_{j=1}^N\norm{W_{u_j,\varphi_j}}_{S_r}^r
\]
by the finite sum inequality for Schatten classes.

Conversely, suppose that $T\in S_r(\Fock^2)$.
By Lemma~\ref{lem:affine-rigidity}, all the composition symbols
$\varphi_j$ are affine. Let $G_\delta$ be the set given in
Lemma~\ref{lem:remove-collisions}. For $f\in\Fock^2$ and
$z\in G_\delta$, define
\[
(S_jf)(z)=u_j(z)f(\varphi_j(z))e^{-|z|^2/2},
\qquad Sf=\sum_{j=1}^N S_jf.
\]
Since $S$ is the restriction of $VT$ to $G_\delta$,
the ideal property gives $\norm{S}_{S_r}\le\norm{T}_{S_r}$.

On the measure space $(G_\delta,\lambda)$, we have
\[
(S_jf)(z)=b_j(z)\langle f,k_{\varphi_j(z)}\rangle,
\]
where $b_j(z)=u_j(z)e^{(|\varphi_j(z)|^2-|z|^2)/2}$.
By the definition of $G_\delta$, the points
$\varphi_1(z),\ldots,\varphi_N(z)$ are $\delta$-separated
for every $z\in G_\delta$. Thus,
Theorem~\ref{thm:evaluation-schatten} gives
\[
\sum_{j=1}^N\norm{S_j}_{S_r}^r
\lesssim\norm{S}_{S_r}^r
\le\norm{T}_{S_r}^r.
\]
It follows from Lemma~\ref{lem:remove-collisions} that
\begin{equation}\label{eq:lift-bound}
\norm{W_{u_j,\varphi_j}f}_2^2
\lesssim\norm{S_jf}_{L^2(G_\delta,\lambda)}^2,
\qquad f\in\Fock^2.
\end{equation}
Define $L_j$ on $\operatorname{ran}S_j$ by
$L_j(S_jf)=W_{u_j,\varphi_j}f$.
By \eqref{eq:lift-bound}, $L_j$ is well-defined and bounded.
Extending $L_j$ by continuity to $\overline{\operatorname{ran}S_j}$
and by zero on $(\overline{\operatorname{ran}S_j})^\perp$, 
we obtain a bounded operator
$L_j:L^2(G_\delta,\lambda)\to\Fock^2$ satisfying
\[
W_{u_j,\varphi_j}=L_jS_j.
\]
Therefore, by the ideal property of Schatten classes,
$W_{u_j,\varphi_j}\in S_r(\Fock^2)$ for every $j=1,\ldots,N$.
Moreover,
\[
\sum_{j=1}^N\norm{W_{u_j,\varphi_j}}_{S_r}^r
\lesssim\sum_{j=1}^N\norm{S_j}_{S_r}^r
\lesssim\norm{T}_{S_r}^r.
\]
\end{proof}

Theorem~\ref{thm:evaluation-schatten} also yields the following
characterization of Schatten class membership for the
weighted composition operator.

\begin{corollary}\label{cor:single-schatten}
Let $0<r<\infty$, $u\in H(\C^n)$ and
$\varphi:\C^n\to\C^n$ be an entire map.
For every Borel set $E\subset\C^n$, define
\[
\mu_{u,\varphi}(E)=\int_{\varphi^{-1}(E)}
|u(z)|^2e^{|\varphi(z)|^2-|z|^2}\,d\lambda(z).
\]
Then $W_{u,\varphi}\in S_r(\Fock^2)$ if and only if
$(\mu_{u,\varphi}(Q_k))_{k\in\Z^{2n}}\in\ell^{r/2}$.
Moreover,
\[
\norm{W_{u,\varphi}}_{S_r}^r
\asymp\sum_{k\in\Z^{2n}}\mu_{u,\varphi}(Q_k)^{r/2},
\]
where the constants depend only on $n$ and $r$.
\end{corollary}

\section{Pullback measures and examples}

In this section, we derive an explicit representation of the pullback
measure associated with a weighted composition operator with an affine
symbol. We then give several examples highlighting the differences
between the cases of one and several complex variables.

\subsection{The pullback measure}

Combining Theorem~\ref{thm:main-schatten} with
Corollary~\ref{cor:single-schatten}, we conclude that, for every
$0<r<\infty$, $T\in S_r(\Fock^2)$ if and only if
$(\mu_{u_j,\varphi_j}(Q_k))_{k\in\Z^{2n}}\in\ell^{r/2}$
for every $j=1,\ldots,N$. Moreover,
\begin{equation}\label{eq:full-mass-schatten}
\norm{T}_{S_r}^r\asymp
\sum_{j=1}^N\sum_{k\in\Z^{2n}}\mu_{u_j,\varphi_j}(Q_k)^{r/2},
\end{equation}
where the constants depend only on $n,N,r$ and the
composition symbols.

Since $W_{u,\varphi}^{*}W_{u,\varphi}=T_{\mu_{u,\varphi}}$
for every bounded weighted composition operator $W_{u,\varphi}$,
the criterion in Corollary~\ref{cor:single-schatten} agrees with
the $S_{r/2}$ criterion for positive Toeplitz operators on Fock
spaces established by Isralowitz, Virtanen and Wolf
\cite{IsralowitzVirtanenWolf}.

Now, we give an explicit formula for $\mu_{u,\varphi}$
when $\varphi$ is affine. Let $\varphi(z)=Az+b$ with
$d=\operatorname{rank}A\ge1$. By the singular value decomposition,
we may write
\[
A=U\begin{pmatrix}\Sigma&0\\0&0\end{pmatrix}V^*,
\qquad
\Sigma=\operatorname{diag}(\sigma_1,\ldots,\sigma_d),
\qquad \sigma_\ell>0,
\]
where $U$ and $V$ are unitary matrices. With respect to the decomposition
$\C^n=\C^d\times\C^{n-d}$, write $U^*b=(b_1,b_2)$ and define
\begin{equation}\label{eq:fibre-norm}
H(x)=\pi^{-(n-d)}
\int_{\C^{n-d}}|u(V(x,y))|^2e^{-|y|^2}\,dV(y).
\end{equation}
Thus, $H(x)$ is the squared Fock norm of $u(V(x,\cdot))$
on $\C^{n-d}$, understood in the extended sense. When $d=n$, we set $H(x)=|u(Vx)|^2$.

\begin{proposition}\label{prop:fibre-density}
With the preceding notation, the measure $\mu_{u,\varphi}$ is supported
on the affine subspace
\[
M=U(\C^d\times\{b_2\}).
\]
Let $dV_d$ denote the Lebesgue measure on $M$ induced by
the isometry $\xi\mapsto U(\xi,b_2)$. Then, for almost every
$\xi\in\C^d$,
\begin{equation}\label{eq:fibre-density}
\frac{d\mu_{u,\varphi}}{dV_d}\bigl(U(\xi,b_2)\bigr)
=\frac{H(\Sigma^{-1}(\xi-b_1))}{\pi^d|\det\Sigma|^2}
e^{|\xi|^2+|b_2|^2-|\Sigma^{-1}(\xi-b_1)|^2}.
\end{equation}
\end{proposition}

\begin{proof}
Let $F$ be a nonnegative Borel function on $\C^n$.
Under the unitary change of variables $z=V(x,y)$, we have
\[
\varphi(V(x,y))=U(\Sigma x+b_1,b_2).
\]
By the definition of $\mu_{u,\varphi}$, Tonelli's theorem and
\eqref{eq:fibre-norm}, we obtain
\[
\int_{\C^n}F(w)\,d\mu_{u,\varphi}(w)
=\frac{1}{\pi^d}\int_{\C^d}
F(U(\Sigma x+b_1,b_2))H(x)
e^{|\Sigma x+b_1|^2+|b_2|^2-|x|^2}\,dV(x).
\]
The change of variables $\xi=\Sigma x+b_1$, whose real Jacobian
is $|\det\Sigma|^2$, yields \eqref{eq:fibre-density}.
\end{proof}

Next, we consider the remaining case $\operatorname{rank}A=0$.

\begin{example}
Let $\varphi\equiv b\in\C^n$. Then $W_{u,b}$ is bounded on
$\Fock^2$ if and only if $u\in\Fock^2$. In this case,
$W_{u,b}$ has rank at most one, and for every $r>0$,
\begin{equation}\label{eq:constant-symbol}
\norm{W_{u,b}}_{S_r}=e^{|b|^2/2}\norm{u}_2.
\end{equation}
The necessity follows from $W_{u,b}1=u$. Conversely, by the
reproducing property,
\[
W_{u,b}f=f(b)u=\langle f,K_b\rangle u.
\]
Since $\norm{K_b}_2=e^{|b|^2/2}$, the only possible nonzero
singular value of $W_{u,b}$ is $e^{|b|^2/2}\norm{u}_2$,
which proves \eqref{eq:constant-symbol}. Moreover,
\[
\mu_{u,b}=e^{|b|^2}\norm{u}_2^2\delta_b,
\]
where $\delta_b$ is the Dirac measure at $b$.
\end{example}

\subsection{Examples}

Unlike nonconstant affine symbols in one complex variable,
those in several complex variables need not be injective.
When $d<n$, formula \eqref{eq:fibre-density} makes explicit the
dependence of the pullback measure on integrals of the weight along
the fibres of $\varphi$. The following examples illustrate how
this distinction affects the characterization of boundedness and
Schatten class membership in terms of $m_{u,\varphi}$.

For convenience, write
\[
m_{u,\varphi}(z)
=|u(z)|e^{(|\varphi(z)|^2-|z|^2)/2}.
\]

\begin{example}
Let
\[
\varphi(z_1,z_2)=(z_1,0),\qquad
u(z_1,z_2)=e^{z_2^2/2}.
\]
Writing $z_2=x+iy$, we have
\[
m_{u,\varphi}(z_1,z_2)=e^{-y^2}\le1.
\]
However,
\[
\norm{W_{u,\varphi}1}_2^2
=\norm{u}_2^2
=\frac{1}{\pi^2}\int_{\C}e^{-|z_1|^2}\,dA(z_1)
\int_{\R^2}e^{-2y^2}\,dx\,dy
=\infty.
\]
Thus, $W_{u,\varphi}$ is not bounded on $\Fock^2(\C^2)$,
although $m_{u,\varphi}$ is bounded on $\C^2$.
\end{example}

\begin{example}
Consider the entire function
\[
g(\zeta)=
\begin{cases}
\dfrac{e^{\zeta^2/2}-1}{\zeta},&\zeta\ne0,\\[4pt]
0,&\zeta=0.
\end{cases}
\]
We first show that
\begin{equation}\label{eq:fock-nonmembership}
g\in\Fock^2(\C)\setminus\Fock^1(\C).
\end{equation}
For $\zeta=x+iy$ with $|\zeta|\ge1$, we have
\[
|g(\zeta)|^2e^{-|\zeta|^2}
\le\frac{2e^{-2y^2}+2e^{-(x^2+y^2)}}{x^2+y^2}.
\]
Splitting $\{|\zeta|\ge1\}$ into the regions $|x|\ge1$ and $|x|<1$,
we see that the right-hand side is integrable. Since $g$ is entire,
the integral over $\{|\zeta|<1\}$ is also finite.
Hence, $g\in\Fock^2(\C)$.

On the other hand, for $x\ge2$ and $|y|\le1$,
the reverse triangle inequality gives
\[
|g(x+iy)|e^{-(x^2+y^2)/2}
\ge\frac{e^{-y^2}}{2\sqrt{x^2+y^2}}
\gtrsim\frac{1}{x}.
\]
Integrating over $\{x\ge2,\ |y|\le1\}$ implies
$g\notin\Fock^1(\C)$, which proves \eqref{eq:fock-nonmembership}.

Fix $a\in\C$ with $0<|a|<1$ and define
\[
\varphi(z_1,z_2)=(az_1,0),\qquad
u(z_1,z_2)=g(z_2).
\]
Let $\{e_{k,\ell}:k,\ell\in\mathbb{N}_0\}$ be the standard
orthonormal basis of $\Fock^2(\C^2)$, where
\[
e_{k,\ell}(z_1,z_2)=\frac{z_1^kz_2^\ell}{\sqrt{k!\ell!}}.
\]
Then
\[
W_{u,\varphi}e_{k,\ell}(z_1,z_2)
=
\begin{cases}
\dfrac{a^kz_1^k}{\sqrt{k!}}g(z_2),&\ell=0,\\[4pt]
0,&\ell\ge1.
\end{cases}
\]
The nonzero images of the basis vectors are mutually orthogonal,
with norms $\norm{g}_2|a|^k$, which tend to zero as $k\to\infty$.
Consequently, $W_{u,\varphi}$ is compact and its nonzero singular
values are $\norm{g}_2|a|^k$, $k\ge0$. Hence, for every $r>0$,
\begin{equation}\label{eq:tensor-schatten}
\norm{W_{u,\varphi}}_{S_r}^r
=\frac{\norm{g}_2^r}{1-|a|^r}<\infty.
\end{equation}
However,
\[
m_{u,\varphi}(z_1,z_2)
=e^{-(1-|a|^2)|z_1|^2/2}|g(z_2)|e^{-|z_2|^2/2}.
\]
By Tonelli's theorem and \eqref{eq:fock-nonmembership},
\[
\int_{\C^2}m_{u,\varphi}(z)\,dV(z)=\infty.
\]
Thus, $W_{u,\varphi}$ belongs to every Schatten class $S_r$,
$0<r<\infty$, but $m_{u,\varphi}\notin L^1(\C^2,dV)$.
In particular, the pointwise $L^1$ condition is not necessary
for $W_{u,\varphi}\in S_1$.
\end{example}

A further distinction between one and several complex variables
lies in the geometry of the coincidence sets of distinct affine
symbols. In one complex variable, such a set contains at most one
point, whereas in several complex variables it may be an affine
subspace of positive dimension and hence unbounded, even when
both linear parts are invertible.

\begin{example}
Let $0<a,b,c<1$ with $b\ne c$, and define
\[
\varphi_1(z_1,z_2)=(az_1,bz_2),\qquad
\varphi_2(z_1,z_2)=(az_1,cz_2).
\]
Although both linear parts are invertible, the coincidence set
\[
\{z\in\C^2:\varphi_1(z)=\varphi_2(z)\}
=\{(z_1,0):z_1\in\C\}
\]
is an unbounded complex hyperplane. In particular,
$\inf_{z\in\C^2}|\varphi_1(z)-\varphi_2(z)|=0$.

With respect to the standard orthonormal basis
$\{e_{k,\ell}:k,\ell\in\mathbb{N}_0\}$ of $\Fock^2(\C^2)$,
we have
\[
C_{\varphi_1}e_{k,\ell}=a^kb^\ell e_{k,\ell},\qquad
C_{\varphi_2}e_{k,\ell}=a^kc^\ell e_{k,\ell}.
\]
Hence, for every $r>0$,
\[
\norm{C_{\varphi_1}}_{S_r}^r
=\frac{1}{(1-a^r)(1-b^r)},\qquad
\norm{C_{\varphi_2}}_{S_r}^r
=\frac{1}{(1-a^r)(1-c^r)}.
\]
Moreover, since both operators are positive and diagonal with
respect to the same orthonormal basis, we obtain
\[
\begin{aligned}
\norm{C_{\varphi_1}+C_{\varphi_2}}_{S_r}^r
&=\frac{1}{1-a^r}\sum_{\ell=0}^\infty(b^\ell+c^\ell)^r\\
&\le\frac{2^{\max\{r-1,0\}}}{1-a^r}
\left(\frac{1}{1-b^r}+\frac{1}{1-c^r}\right)<\infty.
\end{aligned}
\]
This example illustrates that Theorem~\ref{thm:main-schatten}
applies even when the composition symbols coincide on an
unbounded affine subspace and fail to be uniformly separated.
\end{example}

\section*{Author contributions}

All authors contributed equally to the research,
development, and writing of this manuscript.
All authors read and approved the final manuscript.

\section*{Conflict of interest}

The authors declare that they have no conflicts
of interest.

\section*{Data availability statement}

No datasets were generated or analyzed during
the current study.

\section*{AI disclosure}
During the preparation of this manuscript, the authors used ChatGPT (OpenAI) for English language editing and assistance in reviewing mathematical arguments, including identifying potential gaps and discussing possible proof strategies. All mathematical statements and proofs were independently verified by the authors, who take full responsibility for the content of the manuscript.

\end{document}